\documentclass[twoside,11pt,reqno]{amsart}
\usepackage{amsmath,amssymb,amscd,mathrsfs, todonotes,appendix}
\usepackage{graphics,verbatim}
\usepackage{todonotes}
\usepackage{enumitem}
\usepackage{hyperref}
\usepackage{setspace} 
\usepackage{tikz}

\usepackage{xcolor}

\usepackage{float} 
\usepackage[labelformat=empty]{caption}
\usepackage{fancybox} 

\newcommand{\losemi}{{\otimes \kern -.78em \ltimes}}
\newcommand{\rosemi}{{\otimes \kern -.78em \rtimes}}

\newcommand{\Hom}{\ensuremath{\operatorname{Hom}}}

\newcommand{\Ind}{\ensuremath{\operatorname{ind}}}

\newcommand{\Rad}{\ensuremath{\operatorname{Rad} }}

\newcommand{\Tilt}{\operatorname{Tilt}}

\newcommand{\Ext}{\operatorname{Ext}}

\newcommand{\ind}{\operatorname{ind}}

\renewcommand{\a}{\alpha}

\newcommand{\tr}{\ensuremath{\operatorname{tr} }}

\newcommand{\la}{\lambda}

\newcommand{\cC}{\mathcal C}

\newcommand{\soc}{\operatorname{soc}}

\newcommand{\cc}{{\mathcal C}}

\makeatletter
\newcommand{\leqnomode}{\tagsleft@true}
\newcommand{\reqnomode}{\tagsleft@false}
\makeatother

\newtheorem{theorem}{Theorem}[subsection]

\makeatletter\let\c@fact\c@theorem\makeatother

\makeatletter\let\c@note\c@theorem\makeatother

\newtheorem{lemma}{Lemma}[subsection]
\makeatletter\let\c@lemma\c@theorem\makeatother

\makeatletter\let\c@lemma\c@theorem\makeatother

\makeatletter\let\c@quest\c@theorem\makeatother

\newtheorem{prop}{Proposition}[subsection]
\makeatletter\let\c@prop\c@theorem\makeatother

\makeatletter\let\c@conj\c@theorem\makeatother

\makeatletter\let\c@cor\c@theorem\makeatother

\newtheorem{defn}{Definition}[subsection]
\makeatletter\let\c@defn\c@theorem\makeatother

\theoremstyle{definition}

\newtheorem{remark}{Remark}[subsection]
\makeatletter\let\c@remark\c@theorem\makeatother

\makeatletter\let\c@example\c@theorem\makeatother
\numberwithin{equation}{subsection}

\usepackage[capitalise]{cleveref}
\crefname{theorem}{Theorem}{Theorems}
\crefname{fact}{Fact}{Facts}
\crefname{note}{Note}{Notes}
\crefname{lemma}{Lemma}{Lemmas}
\crefname{alg}{Algorithm}{Algorithms}
\crefname{remark}{Remark}{Remarks}
\crefname{example}{Example}{Examples}
\crefname{prop}{Proposition}{Propositions}
\crefname{conj}{Conjecture}{Conjectures}
\crefname{cor}{Corollary}{Corollaries}
\crefname{defn}{Definition}{Definitions}
\crefname{equation}{\!\!}{\!\!} %Remove spacing around phantom equation name

\newcounter{listequation}

\begin{document}

\title{Tilting shells and their applications to finite-dimensional $G$-modules}

\begin{abstract} Let ${\mathcal C}$ be a highest weight category which has the following properties: (i) it is Artinian with a duality and  (ii) is lower finite. Then for any $M\in {\mathcal C}$ the concept of 
tilting shell is introduced along with an algorithm for its construction. This is a minimal tilting module (with respect to certain properties) admitting $M$ as a subquotient.  Key structural properties of the tilting shell are given along with demonstrated connections on minimal tilting complexes via the work of Gruber.   

Let $G$ be a simple, simply connected algebraic group over a field of positive characteristic.   For a finite-dimensional rational $G$-module $M$, one can consider a truncated subcategory of $G$-modules containing 
$M$ which gives rise to its tilting shell. The tilting shell and its construction are applied to demonstrate the uniqueness of certain $G$-lifts of projective indecomposable modules for the Frobenius kernels of $G$.    
    
\end{abstract}

\author{\sc Christopher P. Bendel}
\address
{Department of Mathematics, Statistics and Computer Science\\
University of
Wisconsin-Stout Polytechnic\\
Menomonie\\ WI~54751, USA}
\thanks{Research of the first author was supported in part by an AMS-Simons Research Enhancement Grant for PUI Faculty}
\email{bendelc@uwstout.edu}

\author{\sc Daniel K. Nakano}
\address
{Department of Mathematics\\ University of Georgia \\
Athens\\ GA~30602, USA}
\thanks{Research of the second author was supported in part by
NSF grant DMS-2401184}
\email{nakano@math.uga.edu}

\author{\sc Cornelius Pillen}
\address{Department of Mathematics and Statistics \\ University
of South
Alabama\\
Mobile\\ AL~36688, USA}
%\thanks{Research of the third author was supported in part by Simons Foundation Collaboration Grant 245236}
\email{pillen@southalabama.edu}

\author{Paul Sobaje}
\address{Department of Mathematical Sciences \\
          Georgia Southern University\\
          Statesboro, GA~30458, USA}
\email{psobaje@georgiasouthern.edu}

\maketitle
\section{Introduction}

\subsection{Lifting $G_r$ Projective Modules} Let $k$ be an algebraically closed field of characteristic $p>0$, and let $G$ be a simple, simply connected algebraic group scheme defined over ${\mathbb F}_{p}$.  A problem of much interest has been to find a $G$-structure for the projective indecomposable $G_r$-modules, where $G_r$ is the $r$th Frobenius kernel of $G$.  Two conjectures have guided this investigation: (i) the Humphreys-Verma Conjecture, which posits that all $G_r$-projective indecomposable modules indeed lift to $G$-modules, and (ii) Donkin's Tilting Module Conjecture, which originally claimed that they all lift to tilting modules for $G$. The projective indecomposable modules for $G_{1}$ naturally identify as those for the restricted enveloping algebra of the Lie algebra of $G$. 

The Tilting Module Conjecture, and hence the Humphreys-Verma Conjecture, are known to hold when $p \ge 2h-4$, where $h$ is the Coxeter number of $G$. Furthermore, these conjectures have been verified in many other low rank cases.  Several years ago the authors found counterexamples to the Tilting Module Conjecture \cite{BNPS20}, \cite{BNPS22b}.  These counterexamples, however, did not disprove the Humphreys-Verma Conjecture.  In recent work, Donkin and Geranios \cite{DG26} have proved that the Humphreys-Verma Conjecture holds in at least one case in which the Tilting Module Conjecture fails.  They note that this opens the door for finding new and interesting avenues for understanding $G$-structures on such modules. 

The first natural question to ask is, ``Is there a unique $G$-structure on a projective indecomposable $G_{r}$-module?''.  To date, the only known general results are that there is a unique $G$-structure (which is tilting) when $p \ge 2h-2$, and for $SL_3$ in all characteristics \cite{Don17}.  

In this paper, we prove (cf. Theorem \ref{T:main2}) that one has a general uniqueness result that holds for all primes. 

\begin{theorem}\label{T:main} Let $Q_r(\lambda)$ be a projective indecomposable $G_r$-module and assume that $M$ is a $G$-module such that 
$M|_{G_{r}}\cong Q_r(\lambda)$.  If $M$ has either a good filtration or a Weyl filtration, then 
\begin{itemize} 
\item[(a)] $M$ is a tilting module;
\item[(b)] this is the unique $G$-structure on $Q_r(\lambda)$.
\end{itemize} 
\end{theorem}

This result demonstrates that when a single projective indecomposable $G_r$-module lifts to a tilting module, the lift is unique. In many cases, the Tilting Module Conjecture might fail for that particular group and prime, but this result can be applied for individual modules.  Given the aforementioned comments that not all lifts are tilting, one could further ask if a more general uniqueness result is true. 
At present, the authors do not have an answer to that question.

\subsection{Tilting Shells and Minimal Tilting Complexes}
The uniqueness result above is proven by realizing any lift of $Q_r(\lambda)$ as a subquotient of a tilting module having weights bounded by those of $Q_r(\lambda)$.  Work by Gruber \cite{G23} demonstrates that every finite-dimensional $G$-module $M$ can be realized in a canonical way as a subquotient of a tilting module.  We will call this the \textit{tilting shell of} $M$, and denote it as $T(M)$.  What Gruber actually does is assign to $M$ a minimal complex of tilting modules denoted as $C_{\text{min}}(M)$.  The tilting shell $T(M)$ then corresponds to the $0$-th term of this complex.

Gruber's definition of $C_{\text{min}}(M)$ comes from the categorical equivalence between the bounded homotopy category of tilting modules for $G$ and the bounded derived category of finite-dimensional $G$-modules. From this one can construct $T(M)$. One of the main results of this paper involves giving a concrete realization of $T(M)$ by generalizing  Ringel's proof of the existence of tilting modules.  The main advantage to our approach is the way in which one can apply this to $G_r$-projective modules.

Minimal tilting complexes and tilting shells both naturally connect to the good filtration dimension of an object, a concept first introduced by Friedlander and Parshall \cite{FP86} in the context of $G$-modules.  Donkin's Tilting Module Conjecture can thus be interpreted as conjecturing that every projective indecomposable $G_r$-module lifts to a $G$-module whose minimal complex is concentrated in degree $0$, or equivalently that projective indecomposable $G_r$-module lifts to a $G$-module having good filtration dimension $0$.  Consequently, we now have a more general framework for studying the Humphreys-Verma Conjecture when the Tilting Module Conjecture fails.

\subsection{Contents} The theory of tilting shells will be developed in the more general context of highest weight categories.  The details and notation of such categories will be recalled in Section~\ref{S:main}, along with the key concepts involving filtrations and truncated categories.   Section \ref{S:shell} is devoted to constructing a tilting shell, with its key properties given in Theorem \ref{T:Tiltsubquot}.   In Section \ref{S:min}, these results are related to Gruber's \cite{G23} construction of minimal tilting complexes.  Finally, in Section \ref{S:Q}, we return to the context of rational $G$-modules and use tilting shells and the methods of their construction to prove Theorem \ref{T:main} (cf. Theorem \ref{T:main2}).

\subsection{Acknowledgements} The authors would like to thank Jonathan Gruber for providing insights into the aformentioned equivalence involving the homotopy category of tilting modules and the bounded derived category of $G$-modules. In particular, the authors sought to use the original definitions of highest weight categories due to Cline, Parshall and Scott \cite{CPS88} and their subsequent papers \cite{CPS89} 
to develop the theory of tilting shells.

%%%%%%
%%%%%%

\section{Highest Weight Categories}\label{S:main}

\subsection{} For this paper, the convention will be to start with the precise definition of a highest weight category as first given in \cite[Definition~3.1]{CPS88}  by Cline, Parshall and Scott (CPS). 

A locally Artinian category is an abelian category $\cC$ such that any directed union of subobjects lies in $\cC$ and every object in $\cC$ is a union of subobjects of finite length.
The category $\cC$ is said to satisfy the Grothendieck condition if, for any subobject $B$ and any family $\{A_i\}$ of subobjects of an object $X$:
\begin{equation} \label{eq:GroCond}
B \cap \left( \bigcup\nolimits_i A_i\right) = \bigcup\nolimits_i (B \cap A_i).
\end{equation}

\begin{defn}\label{def:hwc}
A {\em highest weight category} is a locally Artinian category $\cC$ with enough injectives, satisfying \eqref{eq:GroCond}, and 
 equipped with the following datum: 
\begin{itemize}
\item[(a)]   An interval-finite poset $\Lambda$ (i.e., for all $x, y \in \Lambda, \#\{z\in \Lambda ~|~x< z < y\} < \infty$).
\item[(b)]  A complete collection $\{L(\lambda)\}_{\lambda\in \Lambda}$ of non-isomorphic simple objects. 
%Each $L(\lambda)$ admits an injective hull $I(\lambda)$ in $\cC$.
\item[(c)]   A collection $\{\nabla(\lambda)\}_{\lambda\in \Lambda}$ of {\em costandard} objects in the following sense:
\begin{itemize}
\item[(i)] There is an embedding $L(\lambda) \hookrightarrow \nabla(\lambda)$.
\item[(ii)]  If $[\nabla(\lambda)/L(\lambda): L(\mu)] \neq 0$, then $\mu < \lambda$.
\item[(iii)]  For $\lambda,\mu\in \Lambda$, both $\dim \Hom_\cC(\nabla(\lambda), \nabla(\mu))$ and $[\nabla(\lambda):L(\mu)]$ are finite.
\end{itemize}
\item[(d)] Each injective hull $I(\lambda)$ of $L(\lambda)$ has a $\nabla$-filtration $(F_i(\lambda))_{i\geq 0}$ such that
\begin{itemize}
\item[(i)] $I(\lambda) = \bigcup_{i\geq 0} F_i(\lambda)$.
\item[(ii)] $F_0(\la) = \{0\}$.
\item[(iii)]  $F_{i+1}(\lambda) / F_i(\lambda) \simeq \begin{cases}
\nabla(\lambda) &$\text{$i=0$}$ ;
\\
\nabla(\mu_i) ~\textup{for some}~ \mu_i > \lambda & $\text{$i> 0$}$ .
\end{cases}$
\item[(iv)] For any $\nu \in \Lambda$, $\#\{i\geq 0 ~|~ \mu_i = \nu\} < \infty$. 
\end{itemize}
\end{itemize}
\end{defn} 
\vskip .5cm 
Lai, Nakano and Wilbert have defined the notion of costandardly stratified categories which are a direct generalization of the aformentioned original definition by CPS (cf. 
 \cite[Definition 2.3.1]{LNW25}). 
This requires using the notion of quasi-posets and the modification of Condition (d). 

\subsection{HWC with Duality} Next we will recall the definition due to CPS for a highest weight category with duality $\tau$. Assume that ${\mathcal C}$ is an Artinian category over a field $k$. 
This means that (i) ${\mathcal C}$ is an abelian category, (ii) the Hom-sets are finite-dimensional over $k$, and (iii) every object in ${\mathcal C}$ has a finite composition series. 
A {\em duality} on ${\mathcal C}$ is an equivalence $\tau:{\mathcal C}\rightarrow {\mathcal C}^{op}$ where ${\mathcal C}^{op}$ is the opposite category such that 
(i) $\tau^{2}=\text{id}$ and (ii) $\tau$ fixes simple objects. For more details, see \cite[Section 1]{CPS89}. 

From this point on in the paper, we will assume that ${\mathcal C}$ is a {\em highest weight category with duality}. This means that ${\mathcal C}$ is an Artinian highest weight category with duality 
$\tau$. See \cite[Definition (1.1)] {CPS89}.  As noted in \cite[Proposition (1.2)]{CPS89}, such a category $\cc$ necessarily has enough projectives. This allows one to use the projective cover of each $L(\la)$ to define a collection of standard objects $\{\Delta(\la)\}_{\la \in \Lambda}$ satisfying properties analogous to those in Definition \ref{def:hwc}:

\begin{itemize}
\item[(a)] There is a surjection  $\Delta(\la) \twoheadrightarrow L(\lambda)$.
\item[(b)]  If $[\Delta(\lambda)/L(\lambda): L(\mu)] \neq 0$, then $\mu < \lambda$.
\item[(c)]  For $\lambda,\mu\in \Lambda$, both $\dim \Hom_\cC(\Delta(\lambda), \Delta(\mu))$ and $[\Delta(\lambda):L(\mu)]$ are finite.
\item[(d)] Each projective cover $P(\lambda)$ of $L(\lambda)$ has a $\Delta$-filtration $(F_i(\lambda))_{i\geq 0}$ such that
\begin{itemize}
\item[(i)] $P(\lambda) = \bigcup_{i\geq 0} F_i(\lambda)$.
\item[(ii)] $F_0(\la) = P(\la)$
\item[(ii)]  $F_{i}(\lambda) / F_{i+1}(\lambda) \simeq \begin{cases}
\Delta(\lambda) &$\text{$i=0$}$ ;
\\
\Delta(\mu_i) ~\textup{for some}~ \mu_i > \lambda & $\text{$i> 0$}$ .
\end{cases}$
\end{itemize}
\end{itemize}
Further, under the $\tau$-duality, one has $^{\tau}\nabla(\la) = \Delta(\la)$ and $^{\tau}\Delta(\la) = \nabla(\la)$.

\subsection{} We record here further key homological properties that follow from \cite[Lemma 3.2]{CPS88}. 

\begin{lemma}\label{L:ext} Let $\cc$ be a highest weight category with duality having weight poset $\Lambda$ as above. Let $\la, \mu \in \Lambda$ and $M$ be in $\cc$.
\begin{itemize}
\item[(a)]  $\Ext_{\cc}^1(\nabla(\mu),\nabla(\la)) \cong \Ext_{\cc}^1(\Delta(\la),\Delta(\mu)) \neq 0$ implies $\la < \mu$.
\item[(b)] $\Ext_{\cc}^1(L(\mu),\nabla(\la)) \cong \Ext_{\cc}^1(\Delta(\la),L(\mu)) \neq 0$ implies $\la < \mu$.
\item[(c)] $\Ext_{\cc}^1(\Delta(\la),M) \neq 0$ implies $\la < \mu$ for some $\mu$ with $[M : L(\mu)] \neq 0$.
\end{itemize}
\end{lemma}

\begin{proof} Parts (a) and (b) are given in \cite[Lemma 3.2]{CPS88} for $\nabla$s, with the isomorphism (and result for $\Delta$s) following from duality.  Part (c) follows inductively from part (b) and the long exact sequence in cohomology, noting that $M$  has a finite composition series.
\end{proof}

\subsection{Good Filtration Dimension and Tilting Objects} Let $M$ be an object in $\cc$.  If there exists a filtration
$$
0 = M_0 \subseteq M_1 \subseteq M_2 \subseteq \cdots \subseteq M_{s-1} \subseteq M_s = M,
$$
such that each (non-zero quotient) $M_i/M_{i-1}$ is isomorphic to a costandard module, then $M$ is said to have a \textit{good filtration}.  Likewise, if a filtration as above exists such that the successive quotients are isomorphic to standard modules, then $M$ is said to have a \textit{Weyl filtration}.  Tilting objects are precisely those objects in $\cc$ possessing both a good filtration and a Weyl filtration.

There is also a more general notion due to Friedlander and Parshall (see \cite[3.3]{FP86}), namely that of  \textit{good filtration dimension}.    

\begin{defn} An object $M$ in $\cc$ has good filtration dimension $\le m$ if any of the following equivalent statements hold:

\begin{enumerate}
\item[(a)]  There is a resolution 
\[
0 \rightarrow M \rightarrow N_0 \rightarrow N_1 \rightarrow \cdots \rightarrow N_m \rightarrow 0
\]
with each $N_i$ having a good filtration.
\item[(b)]  For all $\mu \in \Lambda$, 
\[
\Ext_{\cc}^{m+1}(\Delta(\mu),M)=0.
\]
\item[(c)] For all $\mu \in \Lambda$ and all $j>m$, 
\[
\Ext_{\cc}^{j}(\Delta(\mu),M)=0.
\]
\end{enumerate}
\end{defn} 

An object $M$ has good filtration dimension equal to $m$ if $m$ is minimal among the integers such that $M$ has good filtration dimension $\le m$.  Note that with this terminology, a good filtration object is an object of good filtration dimension $0$.  The \textit{Weyl filtration dimension} of an object is defined dually.

\subsection{Truncated Subcategories}

Let $\lambda \in \Lambda$.  Following \cite[II.A]{rags}, let $\mathcal{C}(\le \lambda)$ (resp., $\mathcal{C}(< \lambda)$) be the Serre subcategory of $\cc$ generaated by $\{L(\mu) ~|~ \mu \leq \la\}$ (resp. $\{L(\mu) ~|~ \mu < \la\}$).    These subcategories are also highest weight categories.  Moreover, since $\tau$ fixes simple objects, it restricts to a duality functor on each of these truncated subcategories.

We will denote by $\tr_{\le \lambda}$ (resp., $\tr_{< \lambda}$) the truncation functor from $\cc$ to $\cc(\le \la)$ (resp. $\cc$ to $\mathcal{C}(< \lambda)$).  These truncation functors are left exact, sending injective objects to injective objects and good filtration objects to good filtration objects.

Let $M$ be any object in $\cc(\leq \la)$. From Lemma \ref{L:ext}(c), it follows that $\Ext_{\cc}^1(\Delta(\la),M) = 0$, which immediately gives the following.

\begin{prop}\label{P:proj} For $\la \in \Lambda$, $\Delta(\la)$ is projective in $\cc(\leq \la)$.
\end{prop}

%%%%%
%%%%%

\section{Building tilting shells}\label{S:shell}

\subsection{} The basic idea behind tilting shells is that one can saturate an object $M$ by stacking standard obejcts ``on top'' of it, and in this way embed $M$ into a good filtration object.  Dually, one can stack this on top of constandard objects, and complete to a tilting object. To finish this construction, one needs to make the further assumption that the highest weight category $\cc$ with duality is ``lower finite.''  That is, for any $\la \in \Lambda$, the set $\{\mu \in \Lambda ~|~ \mu \leq \la\}$ is finite.  We make this additional assumption on $\cc$ for the remainder of the paper.   

\begin{prop}\label{P:Weylsaturation}

Let $\lambda \in \Lambda$ and $M$ be in the truncated subcategory $\mathcal{C}(\le \lambda)$.
\begin{itemize}%[label=\alph*)]
\item[(a)]  There is a good filtration object $V(M)$ in $\mathcal{C}(\leq \lambda)$ such that $M \subseteq V(M)$, and $V(M)/M$ has a Weyl filtration.  In particular, if $M$ has a Weyl filtration, then $V(M)$ is tilting.
\item[(b)] If $M/\tr_{\leq\mu} M$ has a good filtration, then $V(M)/M$ lies in $\mathcal{C}(< \mu)$.
\item[(c)]  If $M$ has good filtration dimension $m\ge 1$, then $V(M)/M$ has good filtration dimension $m-1$.  In particular, $V(M)/M$ is tilting if and only if $m=1$.
\end{itemize}

\end{prop}

\begin{proof}
(a) The idea is to modify Ringel's construction of tilting modules \cite{R91}, replicating several parts of the proof presented in \cite[Lemma II.E.3]{rags}, although applied in a categorical setting.  Fix a numbering $\lambda_1,\lambda_2,\ldots,\lambda_r$ of the weights $\nu \in \Lambda$ with $\nu \le \lambda$ such that $\lambda_i < \lambda_j$ implies $i<j$.  In particular, $\lambda_r=\lambda$.  For each $1 \le i \le r$, we will construct an object $M_i$ in $\cc$ satisfying the following properties:
\begin{enumerate}
\item $M \subseteq M_i$.
\item $M_i/M$ lies in $C(<\lambda)$.
\item $\Ext_{\cc}^1(\Delta(\lambda_j),M_i)=0$ for all $j \ge i$.
\end{enumerate}
Set $M_r=M$, noting that $\Ext_{\cc}^1(\Delta(\lambda),M_r)=0$ since $\Delta(\lambda)$ is projective in $C(\le \lambda)$ by Proposition \ref{P:proj}.  Suppose now that $i<r$ and that $M_{i+1}$ has been constructed satisfying the properties above.  Now let $d=\dim\Ext_{\cc}^1(\Delta(\lambda_i),M_{i+1})$.  By \cite[Lemma 3.2(c)]{CPS88}, $d<\infty$.  If $d=0$, then set $M_i=M_{i+1}$.  Otherwise, choose a basis $\xi_1,\xi_2,\ldots,\xi_d$ for $\Ext_{\cc}^1(\Delta(\lambda_i),M_{i+1})$.  For each $1 \le j \le d$, let
\[
i_j: \Delta(\lambda_i) \rightarrow \Delta(\lambda_i)^{\oplus d}
\]
denote the embedding of $\Delta(\lambda_i)$ into the $j$-th summand of $\Delta(\lambda_i)^{\oplus d}$.  Each such map induces a map in cohomology
\[
i_j^*: \Ext_{\cc}^1(\Delta(\lambda_i)^{\oplus d},M_{i+1}) \rightarrow \Ext_{\cc}^1(\Delta(\lambda_i),M_{i+1}).
\]

Choose $\xi \in \Ext_{\cc}^1(\Delta(\lambda_i)^{\oplus d},M_{i+1})$ such that for each $1 \le j \le d$ we have $i_j^*(\xi)=\xi_j$.  The tuple $(i_1^*,i_2^*,\ldots,i_d^*)$ defines an isomorphism
\[
\Ext_{\cc}^1(\Delta(\lambda_i)^{\oplus d},M_{i+1}) \rightarrow \Ext_{\cc}^1(\Delta(\lambda_i),M_{i+1})^{\oplus d}.
\]

Now define $M_i$ to be such that the short exact sequence 
\begin{equation}\label{E:representative}
0 \rightarrow M_{i+1} \rightarrow M_i \rightarrow \Delta(\lambda_i)^{\oplus d} \rightarrow 0
\end{equation}
is a representative of $\xi$.

Since $M \subseteq M_{i+1}$, one has $M \subseteq M_i$.  Because $M_{i+1}/M$ and $\Delta(\lambda_i)$ both lie in $C(<\lambda)$, $M_i/M$ does as well.  Also, for $j>i$, we have that
\[
\Ext_{\cc}^1(\Delta(\lambda_j),M_{i+1}) =0 \quad \text{and} \quad \Ext_{\cc}^1(\Delta(\lambda_j),\Delta(\lambda_i)^{\oplus d}) =0,
\]
the first being $0$ by construction, the second following from the fact that $\lambda_i \not> \lambda_j$  (cf. Lemma \ref{L:ext}).  Thus $\Ext_{\cc}^1(\Delta(\lambda_j),M_i) =0$.  It only remains to show that $\Ext_{\cc}^1(\Delta(\lambda_i),M_i) =0$.  

Applying the functor $\Hom_{\cc}(\Delta(\lambda_i),-)$ to (\ref{E:representative}), we obtain the following portion of the resulting long exact sequence
\[
\Hom_{\cc}(\Delta(\lambda_i),M_i) \rightarrow \Hom_{\cc}(\Delta(\lambda_i),\Delta(\lambda_i)^{\oplus d}) \rightarrow \Ext_{\cc}^1(\Delta(\lambda_i),M_{i+1})
\]
\[
\rightarrow \Ext_{\cc}^1(\Delta(\lambda_i),M_i) \rightarrow \Ext_{\cc}^1(\Delta(\lambda_i),\Delta(\lambda_i)^{\oplus d}).
\]
The final term in this sequence is $0$, thus, if the homomorphism
\[
\Hom_{\cc}(\Delta(\lambda_i),\Delta(\lambda_i)^{\oplus d}) \rightarrow \Ext_{\cc}^1(\Delta(\lambda_i),M_{i+1})
\]
is surjective, it will follow that $\Ext_{\cc}^1(\Delta(\lambda_i),M_i)=0$.  To see this, we apply the functor $\Hom_{\cc}(\Delta(\lambda_i)^{\oplus d},-)$ to (\ref{E:representative}), obtaining a long exact sequence with a connecting homomorphism
\[
\Hom_{\cc}(\Delta(\lambda_i)^{\oplus d},\Delta(\lambda_i)^{\oplus d}) \rightarrow \Ext_{\cc}^1(\Delta(\lambda_i)^{\oplus d},M_{i+1}).
\]
Since  (\ref{E:representative}) represents $\xi$, this last homomorphism carries $\text{id} \in \Hom_{\cc}(\Delta(\lambda_i)^{\oplus d},\Delta(\lambda_i)^{\oplus d})$ to the element $\xi$.  By functoriality, it follows that the homomorphism $\Hom_{\cc}(\Delta(\lambda_i),\Delta(\lambda_i)^{\oplus d}) \rightarrow \Ext_{\cc}^1(\Delta(\lambda_i),M_{i+1})$ takes each $i_j=i_j^*(\text{id})$ to $\xi_j=i_j^*(\xi_j)$, hence, that this homorphism is surjective.  This shows that $\Ext_{\cc}^1(\Delta(\lambda_i),M_i)=0$.

Continuing in this way, one obtains the object $V(M) :=M_1$ which contains $M$, and which has a good filtration by virtue of its $\Ext$-vanishing with all standard objects.  By construction, $V(M)/M$ has a Weyl filtration, so, if $M$ has a Weyl filtration, $V(M)$ does also and hence is tilting.

(b) If $M/\tr_{\le \mu} M$ has a good filtration, then 
$\Ext_{\cc}^i(\Delta(\nu),M/\tr_{\le \mu} M)=0$ for all $\nu$. Further, by Lemma \ref{L:ext}, for all $\nu \not< \mu$, $\Ext_{\cc}^1(\Delta(\nu),\tr_{\le \mu} M)=0$.  Thus, for all $\nu \not< \mu$, 
\[
\Ext_{\cc}^1(\Delta(\nu), M)=0.
\]
From this, one sees that the only standard objects that will be added above will be those $\Delta(\nu)$ such that $\nu < \mu$, showing that $V(M)/M$ lies in $C(<\mu)$.

(c) Let $\mu \in \Lambda$.  Since $V(M)$ has a good filtration, when we apply the functor $\Hom_{\cc}(\Delta(\mu),-)$ to the short exact sequence
\[
0 \rightarrow M \rightarrow V(M) \rightarrow V(M)/M \rightarrow 0,
\]
one obtain isomorphisms
\[
\Ext_{\cc}^i(\Delta(\mu),V(M)/M) \cong \Ext_{\cc}^{i+1}(\Delta(\mu),M)
\]
for all $i \ge 1$.  This proves that the good filtration dimension of $V(M)/M$ is one less than that of $M$ (unless $M$ is a good filtration object, in which case $V(M)/M = 0$).
\end{proof}

\subsection{} The construction in the previous subsection suggests that $V(M)$ is minimal in the sense of stacking the minimum number of $\Delta(\lambda_i)$s on the object we have built at each stage. Towards a confirmation of that, we first make the following observation about stacking on one layer of $\Delta$s.  

\begin{lemma}\label{L:layer} Let $M$ be an object in $\cc$ and $\la \in \Lambda$ with $\dim\Ext^1_{\cc}(\Delta(\la),M) = d$. Suppose that $V$ is an object in $\cc$ containing $M$ as a subobject with $V/M \cong \Delta(\la)^{\oplus d}$ and $\Ext_{\cc}^1(\Delta(\la),V) = 0$. Suppose further that $W$ is another object in $\cc$ containing $M$ as a subobject such that $W/M \cong \Delta(\la)^{\oplus d'}$ and $\Ext_{\cc}^1(\Delta(\la),W) = 0$. Then there exists an embedding $V \hookrightarrow W$ that preserves the embeddings of $M$ and, hence,  $d' \geq d$.  
\end{lemma}

\begin{proof}
First apply the contravariant functor $\Hom_{\cc}(-,W)$ to the short exact sequence
\[
0 \rightarrow M \rightarrow V \rightarrow \Delta(\lambda)^{\oplus d} \rightarrow 0,
\]
then, since $\Ext^1_{\cc}(\Delta(\lambda)^{\oplus d},W)\cong \Ext^1_{\cc}(\Delta(\lambda),W)^{\oplus d}=0$, from the associated long exact sequence in cohomology, there exists a surjection
\[
\psi: \Hom_{\cc}(V,W) \rightarrow \Hom_{\cc}(M,W).
\]
Let $f:M \rightarrow W$ be an embedding, and choose $g:V \rightarrow W$ such that $\psi(g)=f$.  The proof is complete once it is shown that $g$ is an embedding.

Let $K=\ker g \subseteq V$.  Since $g$ is injective on $M$, the composition
\[
K \rightarrow V \rightarrow V/M
\]
embeds $K$ into $V/M$.  It follows that there is an isomorphism $\ker g \cong \ker \bar{g}$, where $\bar{g}$ is the morphism $\bar{g}: V/M \rightarrow W/M$.  Identifying $V/M$ and $W/M$ with $\Delta(\lambda)^{\oplus d}$ and $\Delta(\lambda)^{\oplus d^{\prime}}$ respectively, write
\[
\bar{g}: \Delta(\lambda)^{\oplus d} \rightarrow \Delta(\lambda)^{\oplus d^{\prime}}.
\]
Since every endomorphism of $\Delta(\lambda)$ is either $0$ or else an isomorphism, it follows that $\ker \bar{g} \cong \Delta(\lambda)^{\oplus b}$ for some $b \le d$.  Therefore, $\ker g \cong \Delta(\lambda)^{\oplus b}$, and since $g$ is injective on $M$, one has that $M \oplus \Delta(\lambda)^{\oplus b}$ embeds into $V$.

Now apply the covariant functor $\Hom_{\cc}(\Delta(\lambda),-)$ to
\[
0 \rightarrow M \rightarrow V \rightarrow \Delta(\lambda)^{\oplus d} \rightarrow 0,
\]
There is an associated long exact sequence
\begin{align*}
0 &\to \Hom_{\cc}(\Delta(\la),M) \overset{\varphi_1}{\to} \Hom_{\cc}(\Delta(\la),V) \to \Hom_{\cc}(\Delta(\la),\Delta(\la)^{\oplus d}) \\
&\overset{\varphi_2}{\to} \Ext_{\cc}^1(\Delta(\la),M) \to \Ext_{\cc}^1(\Delta(\la),V) \cdots.
\end{align*}
Since $\Ext^1_{\cc}(\Delta(\lambda),V)=0$, the map $\varphi_2$ is necessarily surjective. However, since $\Ext_{\cc}^1(\Delta(\lambda),M)$ and $\Hom_{\cc}(\Delta(\lambda,\Delta(\lambda)^{\oplus d})$ have the same dimension ($d$), it must be an isomorphism.   Exactness then implies that $\varphi_1$ is also an isomorphism.

By left exactness of the functor $\Hom_{\cc}(\Delta(\la),-)$, an embedding $M\oplus \Delta(\la)^{\oplus b} \hookrightarrow V$ as above, gives rise to an embedding
\begin{align*}
\Hom_{\cc}(\Delta(\la),M)\oplus\Hom_{\cc}(\Delta(\la),\Delta(\la)^{\oplus b}) &\cong \Hom_{cc}(\Delta(\la),M\oplus \Delta(\la)^{\oplus b}) \\
&\hookrightarrow \Hom_{\cc}(\Delta(\la),V) \overset{\varphi_1}{\cong} \Hom_{\cc}(\Delta(\la),M),
\end{align*}
which is only possible if $b=0$, so that $\ker g = 0$, finishing the proof.
\end{proof}

\subsection{} This next proposition verifies the minimality of the module $V$ constructed in Proposition \ref{P:Weylsaturation}.  

\begin{prop}\label{P:minGoodHull} Let $\lambda \in \Lambda$ and $M$ be in the truncated subcategory $\mathcal{C}(\le \lambda)$.
The generalized Ringel construction in Proposition \ref{P:Weylsaturation} yields the smallest good filtration object $V(M)$ containing $M$ such that $V(M)/M$ has a Weyl filtration.  Specifically, if $V^{\prime}$ is another good filtration object in $\cc(\leq \la)$ containing $M$ such that $V^{\prime}/M$ has a Weyl filtration, then $V^{\prime}/M \cong V(M)/M \oplus N$ for some $N$ in $\cc(\leq \la)$.
\end{prop}

\begin{proof}
Let $V(M)$ be the object constructed in the proof of Proposition \ref{P:Weylsaturation}, and let $W := V(M)/M$.  Suppose that $V^{\prime}$ is another good filtration object containing $M$ such that $W^{\prime} := V^{\prime}/M$ has a Weyl filtration.  We will show that $W^{\prime} \cong W \oplus N$, where $N$ has a Weyl filtration.

As before, fix a numbering $\lambda_1,\lambda_2,\ldots,\lambda_r$ of the dominant weights $\nu$ with $\nu \le \lambda$ such that $\lambda_i < \lambda_j$ implies $i<j$, and where $\lambda_r=\lambda$.  Further, the ordering of the weights may be extended to a total ordering so that each pair of weights is comparable.  That is, if $i < j$, one may say that $\la_i < \la_j$, where we (abusively) use the same notation for inequality. With that assumption, if $X$ is any object in $\cc(\leq \la)$ with a Weyl filtration, $X$ has a canonical filtration by subobjects $X_{\mu}$ such that $X_{\mu}$ contains all Weyl factors $\Delta(\nu)$ for all $\la \geq \nu \ge \mu$.  In particular, one has such filtrations on $W$ and $W^{\prime}$ by subobjects $W_i := W_{\lambda_i}$ and $W^{\prime}_i :=W^{\prime}_{\lambda_i}$.  

Let $V_i$ and $V^{\prime}_i$ respectively denote the inverse images of $W_i$ and $W^{\prime}_i$ under the surjections
\[
V(M) \rightarrow W \qquad \text{and} \qquad V^{\prime} \rightarrow W^{\prime}.
\]
Note that $V_1 = V(M)$, $W_1 = W$, $V_1' = V'$, and $W_1' = W'$.
We will use downward induction on $i$ to show that there is an object $N_i$ such that $W^{\prime}_i \cong W_i \oplus N_i$ and that $V^{\prime}_i \cong V_i \oplus N_i$, where $N_i$ necessarily has a Weyl filtration with factors $\Delta(\nu)$ with $\nu \geq \la_i$.  First, since $\lambda_r=\lambda$, $\Delta(\lambda_r)$ is projective in $\mathcal{C}(\le \lambda)$, so $\Ext_{\cc}^1(\Delta(\lambda_r),M)=0$.  From the construction of $V(M)$, $W$ has no factors $\Delta(\nu)$ with $\nu \geq \la$. It follows that $W_r = 0$ and $V_r = M$.  Defining $N_r := W^{\prime}_r$, clearly  $W^{\prime}_r \cong W_r \oplus N_r$.

Furthermore, since $N_r$ is projective in $\mathcal{C}(\le \lambda)$ (possibly $N_r = 0$), $N_r$ cannot extend $M$, so $V_r' \cong M \oplus N_r = V_r \oplus N_r$.

Now let $i<r$, and suppose that it has been shown that
\begin{equation}\label{E:inductionembedding}
W^{\prime}_{i+1} \cong W_{i+1} \oplus N_{i+1} \quad \text{and} \quad V^{\prime}_{i+1} \cong V_{i+1} \oplus N_{i+1}.
\end{equation}
By the construction of $V(M)$, $V_i/V_{i+1} \cong W_i/W_{i+1} \cong \Delta(\lambda_i)^{\oplus d}$ where
\[
d = \dim \Ext^1_G(\Delta(\lambda_i),V_{i+1}).
\]
Let $d' := \dim\Ext_{\cc}^1(\Delta(\la_i),N_{i+1})$ and, following the Ringel construction in Proposition \ref{P:Weylsaturation}, construct the object $N$ so that there is a short exact sequence
$$
0 \to N_{i+1} \to N \to \Delta(\la_i)^{\oplus d'} \to 0
$$
and
$\Ext_{\cc}^1(\Delta(\la_i),N) = 0$.  Thus, $\Ext_{\cc}^1(\Delta(\la_i),V_i\oplus N) = 0$ and $\dim\Ext_{\cc}^1(\Delta(\la_i),V_{i+1}\oplus N_{i+1}) = d + d'$.

Consider now the embedding $V_{i+1}\oplus N_{i+1} \hookrightarrow V_i\oplus N$, with quotient $\Delta(\la_i)^{\oplus (d + d')}$, and the embedding $V_{i+1}\oplus N_{i+1} \cong V_{i+1}' \hookrightarrow V_i'$, with quotient $\Delta(\la_i)^{\oplus d''}$.  By the nature of $V_i'$, $\Ext_{\cc}^1(\Delta(\la_i),V_i') = 0$.   We may now apply Lemma \ref{L:layer}, where $M$, $V(M)$, and $W$ therein are taken to be $V_{i+1}' \cong V_{i+1}\oplus N_{i+1}$, $V_i\oplus N$, and $V_i'$, respectively. We may conclude that $d'' \geq d + d'$ and there is an embedding $V_i\oplus N \hookrightarrow V_i'$ preserving the embedding of $V_{i+1}\oplus N_{i+1}$. Hence, there is a short exact sequence
\[
0 \rightarrow V_i \oplus N \rightarrow V^{\prime}_i \rightarrow \Delta(\lambda_i)^{\oplus (d'' - d - d')} \rightarrow 0.
\]
Since $\Ext^1_{\cc}(\Delta(\lambda_i),V_i\oplus N)=0$, it follows that $V_i$ is a direct summand of $V^{\prime}_i$, completing the inductive step.  

\end{proof}

\subsection{} This allows us to define $T(M)$ and state some properties.

\begin{defn}
For $M$ in $\cc$, denote by $V(M)$ the unique (up-to-isomorphism) minimal good filtration object containing $M$ such that $V(M)/M$ has a Weyl filtration.  The \textbf{tilting shell of $M$} is $T(M) :=V(^{\tau}V(M))$.
\end{defn}

\begin{theorem}\label{T:Tiltsubquot}
$T(M)$ satisfies the following.
\begin{itemize}
\item[(a)]  $T(M)$ is tilting, and it contains a good filtration object $N$ such that $T(M)/N \cong V(M)$.
\item[(b)]  If $M$ is in $\mathcal{C}(\le \lambda)$, then $T(M)$ is in $\mathcal{C}(\le \lambda)$.  Moreover,  $[T(M) : L(\la)] = [M : L(\la)]$. %the multiplicity of $\lambda$ as a weight in $T(M)$ is the same as that of $M$.
\item[(c)]  If $T^{\prime}(M)$ is tilting having a good filtration subobject $N^{\prime}$ such that $M \subseteq T^{\prime}(M)/N^{\prime}$, and such that $(T^{\prime}(M)/N^{\prime})/M$ has a Weyl filtration, then $T^{\prime}(M) \cong T(M) \oplus R$ for some tilting object $R$.
\end{itemize}
\end{theorem}

\begin{proof}
(a) Since $V(M)$ has a good filtration, $^{\tau}V(M)$ has a Weyl filtration.  Proposition \ref{P:Weylsaturation}(a) then implies that $V(^{\tau}V(M))=T(M)$ is tilting. Consequently, 
\[
0 \rightarrow {^{\tau}V(M)} \rightarrow T(M) \rightarrow T(M)/{^{\tau}V(M)} \rightarrow 0,
\]
and $T(M)/{^{\tau}V(M)}$ has a Weyl filtration.  Now ${^{\tau}T(M)} \cong T(M)$, and by $\tau$-dualizing the exact sequence above, the second claim in (a) follows.

(b) This follows directly from the generalized Ringel construction, noting that $\Delta(\lambda)$ is projective in $\mathcal{C}(\le \lambda)$.

(c) Suppose there is such a $T^{\prime}(M)$.  Then $T^{\prime}(M)/N^{\prime}$ has a good filtration and satisfies the hypotheses of Proposition \ref{P:minGoodHull}, so $T^{\prime}(M)/N^{\prime} \cong V(M) \oplus S$ for some $S$ in $\cc$ having a Weyl filtration.  Since $N^{\prime}$ has a good filtration and $S$ has a Weyl filtration, 
\[
\Ext^1_{\cc}(S,N^{\prime})=0.
\]
This shows that
\[
T^{\prime}(M) \cong T^{\prime\prime}(M) \oplus S
\]
where $N^{\prime} \subseteq T^{\prime\prime}(M)$ and $T^{\prime\prime}(M)/N^{\prime} \cong V(M)$.  It follows by $\tau$-duality that ${^{\tau}V(M)} \subseteq T^{\prime\prime}(M)$, and $T^{\prime\prime}(M)/{^{\tau}V(M)} \cong {^{\tau}N}$, this last object having a Weyl filtration.  Applying Proposition \ref{P:minGoodHull} again (with ${^{\tau}V(M)}$ in the role of $M$), it follows that $T^{\prime\prime}(M) \cong V({^{\tau}V(M)}) \oplus R$ for some tilting object $R$.  Since $T(M) = V({^{\tau}V(M)})$, this proves the final claim.
\end{proof}

\begin{remark}\label{R:Gruber} In Section \ref{S:min} below, we will discuss Gruber's work \cite{G23} on minimal tilting complexes, and discuss how a tilting shell $T(M)$ can be recovered in that context.
\end{remark} 

\subsection{} We conclude this section with an observation that follows readily from the construction of $T(M)$ and Proposition \ref{P:Weylsaturation}(c).

\begin{prop}
If $M \cong {^{\tau}M}$, and $M$ has good filtration dimension $1$, then there is a tilting object $T^{\prime}$ such that 
\[
\begin{tikzpicture}[scale=1]
    % Define nodes with absolute vertical coordinates
    \node (top) at (1, 2) {$T^{\prime}$};
    \node (left) at (-1, 1) {$T(M)$};
    \node (left2) at (0, 1) {$\cong$};
    \node (left3) at (1, 1) {$M$};
    \node (bot) at (1, 0) {$T^{\prime}$};

    % Draw edges
    \draw (bot) -- (left3);
    \draw (left3) -- (top);
\end{tikzpicture}
\]
\end{prop}

%%%%%
%%%%%

\section{Minimal Tilting Complexes}\label{S:min}

\subsection{} The tilting shell $T(M)$ constructed in Section~\ref{S:shell} turns out to be isomorphic to another natural tilting object that is associated to $M$ via the work of Gruber \cite{G23}.   Gruber showed that one can assign to $M$ a minimal tilting complex $C_{\text{min}}(M)$, which is a bounded cochain complex of tilting objects
\[
0 \rightarrow T_{-n} \rightarrow  \cdots \rightarrow T_{-1} \rightarrow T_0 \rightarrow T_1 \rightarrow \cdots \rightarrow T_m \rightarrow 0
\]
having cohomology
\[
\operatorname{H}^i(C_{\text{min}}(M)) \cong
\begin{cases}
    M,  & \text{if } i=0 \\
    0,       & \text{otherwise.}
\end{cases}
\]
The minimality of the complex means that the tilting objects $T_i, -n \le i \le m$, and the differentials between them, are all nonzero.  Gruber shows that the length of this complex corresponds to the Weyl filtration and good filtration dimensions of $M$.  Specifically, in the subscripts above, $n$ is the Weyl filtration dimension of $M$, and $m$ is its good filtration dimension.

The definition of the minimal complex arises in the following way.  Denote by $\Tilt(\cc)$ the additive subcategory of tilting objects in $\cc$.  There are canonical functors
\[
\iota: \cc \rightarrow D^b(\cc), \qquad  \mathfrak{T}: K^b(\Tilt(\cc)) \rightarrow D^b(\cc),
\]
with $\iota$ an embedding, and $\mathfrak{T}$ an equivalence.  Accordingly, for an object $M$ in $\cc$ there is a homotopy class $[C(M)]$ in $K^b(\Tilt(\cc))$ such that
\[
\iota(M)=\mathfrak{T}([C(M)]).
\]
Among the representatives of $[C(M)]$, one can choose a minimal complex $C_{\mathrm{min}}(M)$ that is unique up to isomorphism of cochain complexes.  This is the \textit{minimal tilting complex} of $M$.

\subsection{} One property of the complex $C_{\mathrm{min}}(M)$ (see \cite[Lemma 2.6]{G23}) is that if $C$ is another bounded cochain complex of tilting objects that is homotopy equivalent to $C_{\mathrm{min}}(M)$, then $C_{\mathrm{min}}(M)$ is a direct summand of $C$ in the category of bounded cochain complexes of objects in $\cc$.  From this we prove the following.

\begin{prop}
For $M$ in $\cc$, the tilting shell $T(M)$ is isomorphic to the term $T_0$ in $C_{\mathrm{min}}(M)$.
\end{prop}

\begin{proof}
Let  $C_{\mathrm{min}}(M)$ be given by the complex
\[
0 \rightarrow T_{-n} \xrightarrow{d_{-n}}  \cdots \xrightarrow{d_{-2}} T_{-1} \xrightarrow{d_{-1}} T_0 \xrightarrow{d_0} T_1 \xrightarrow{d_1} \cdots \xrightarrow{d_{m-1}} T_m \rightarrow 0.
\]
The fact that $\text{ker}(d_{i-1})=\text{im}(d_{i})$ for $i \le -1$ and the fact that each $T_{i}$ is tilting, implies that $\text{im}(d_{i})$ has a good filtration for $i \le -1$.  By a dual arguemnt, $\text{im}(d_i)$ has a Weyl filtration for each $i \ge 0$.  We have then that $\text{im}(d_0) \cong T_0/\text{ker}(d_0)$ has a Weyl filtration, and that $M \cong \text{ker}(d_0)/\text{im}(d_{-1})$ with $\text{im}(d_{-1})$ having a good filtration.  This shows that $T_0$ is tilting containing $M$ as a subquotient in the way that satisfies the hypotheses of Theorem \ref{T:Tiltsubquot}(3), so $T(M)$ is a direct summand of $T_0$.

One can now use tilting shells to construct a complex $C(M)=(W_{\bullet},d^{\prime}_{\bullet})$ in $K^b(\Tilt(\cc))$ that is homotopy equivalent to $C_{\mathrm{min}}(M)$.  Set $W_0=T(M)$, and set $W_{-1}$ to be the tilting shell of the good filtration subobject $N$ of $T(M)$ such that $T(M)/N \cong V(M)$.  Since $N$ has a good filtration, it is a quotient of its tilting shell, and we set the differential $d^{\prime}_{-1}$ so that $\text{im}(d^{\prime}_{-1}) =N$.  Similarly, set $W_1$ equal to the tilting shell of $V(M)/M$.  Since $V(M)/M$ has a Weyl filtration, it is a subobject of $W_1$, and let some such inclusion be the differential $d^{\prime}_0$.  

With these choices, $H^0(W_{\bullet}) \cong M$.  We can now build out the complex in both directions by tilting shells.  To the right, set $W_2$ to be the tilting shell $T(W_1/(\text{im}(d^{\prime}_0))$.  Note that as $W_1$ is the tilting shell of the Weyl filtration object $\text{im}(d^{\prime}_0)$, then $W_1/(\text{im}(d^{\prime}_0)$ by construction has a Weyl filtration.  By Proposition \ref{P:Weylsaturation}(c), the good filtration dimension of $W_1/(\text{im}(d^{\prime}_0)$ is one less than that of $\text{im}(d^{\prime}_0)$, which in turn has good filtration dimension one less than that of $M$.  
Continuing in this way, one can define $W_i$, $i \ge 2$.

From the length of $C_{\mathrm{min}}(M)$, the good filtration dimension of $M$ is $m$.  Since the good filtration dimension of $\text{im}(d^{\prime}_0)$ is $m-1$, and $\text{im}(d^{\prime}_i)$ has good filtration dimension one less than that of $\text{im}(d^{\prime}_{i-1})$, it will follow that $\text{im}(d^{\prime}_{m-1})$ has a good filtration.  Thus $\text{im}(d^{\prime}_{m-1})$ is tilting, and so $W_m=\text{im}(d^{\prime}_{m-1})$ will be the last nonzero term of the complex.  Similarly, by a dual argument, we can construct the complex to the left, with $W_{-n}$ being the first nonzero term.  The complex $C(M)$ will then have the desired cohomology.  By minimality, $C_{\mathrm{min}}(M)$ is a summand of $C(M)$.  On the other hand, $W_0$ is a summand of $T_0$.  Thus the complexes are isomorphic, and the result follows.
\end{proof}

This result shows not only that the tilting shell $T(M)$ can be defined in terms of minimal tilting complexes, but also that the converse is true.  That is, one can construct a minimal tilting complex for $M$ from the process of forming tilting shells.  In later applications, having these two perspectives will turn out to be useful.

%%%%
%%%%

\section{Application to $G$-structures on $Q_r(\lambda)$}\label{S:Q}

\subsection{Notation} Throughout this section, let  $k$ be an algebraically closed field of characteristic $p>0$. Let $G$ be a simple, simply connected algebraic group scheme defined over ${\mathbb F}_{p}$ 
and $T$ be a fixed split maximal torus in $G$.  Moreover, let $\Phi$ be the root system associated to $(G,T)$, with $\Phi^{\pm}$ designating the sets of positive and negative roots respectively. The half-sum of the positive roots is $\rho$, and the set of simple roots is $\Delta=\{\alpha_1,\dots,\alpha_{n}\}$, where $n$ is the rank of $T$.  The Borel subgroup determined by the negative root subgroups is denoted by $B$, and $U$ is its unipotent radical.

Let $W$ be the Weyl group of $G$, having longest element $w_0$.  The highest short root is $\alpha_0$, with associated coroot $\alpha_0^{\vee}$.
The Coxeter number of $G$ is $h$.  The weight lattice, denoted $X$, is equipped with a partial order $\le$ defined by $\mu \leq \la$ iff $\la - \mu = \sum_{\a \in \Delta}n_{\a}\a$ for $n_{\a} \in {\mathbb Z}_{\geq 0}$.  %There is a coarser partial order $\uparrow$, which is the strong linkage relation explained in \cite[II.6.4]{rags}.  
There are subsets of $p^r$-restricted weights and dominant weights denoted by
\[
X_r \subseteq X^+ \subseteq X.
\]
\noindent 
Let $F^{r}:G\rightarrow G$ be the $r$th iteration of the  Frobenius morphism, and $G_{r}$ be the scheme theoretic kernel of this map which is often called the 
{\em $r$th Frobenius kernel}. 

\subsection{Families of $G$-modules and $G_r$-modules} The category of rational $G$-modules forms a highest weight category (as defined in Section \ref{S:main}) with the set $X^+$ of dominant weights being the relevant (lower finite) poset. For each dominant weight $\lambda$, there are four indecomposable $G$-modules of highest weight $\lambda$ that are particularly important in the study of $G$-modules.  In the framework of highest weight categories, one has the simple module $L(\lambda)$, the costandard (or induced) module $\nabla(\lambda)$, the standard (or Weyl) module $\Delta(\lambda)$, and the indecomposable tilting module $T(\lambda)$.  For a given $\lambda$, either all of these modules just listed are isomorphic, or else they are all pairwise non-isomorphic.

Associated to $G$ is an anti-automorphism $\tau$ (that sends positive root subgroups to negative, cf. \cite[II.2.12]{rags}) that defines a $\tau$-dual structure on any $G$-module $M$, denoted $^{\tau}M$.  The modules $\nabla(\lambda)$ and $\Delta(\lambda)$ are $\tau$-dual to each other, while the modules $L(\lambda)$ and $T(\lambda)$ are self-dual under $\tau$. This $\tau$-duality on the category of rational $G$-modules is a duality in the categorical sense of Section \ref{S:main}.  More precisely, for a dominant weight $\la$, the truncated category $C(\leq \la)$ (or $C(< \la)$), with $\Lambda := \{\mu \in X^+ ~|~ \mu \leq \la\}$ (or $\Lambda := \{\mu \in x^+ ~|~ \mu < \la\}$), forms a highest weight category with duality.   

For the Frobenius kernels, $G_{r}$, the simple modules and injective hulls of the simples are parametrized by the $p^{r}$-restricted weights $X_{r}$. For $\lambda\in X_{r}$, one has 
\vskip .15cm 
$\bullet$ $L_r(\lambda)$ (simple), 
\vskip .15cm
$\bullet$ $Q_{r}(\lambda)$ (injective hull of $L_{r}(\lambda)$) and $\widehat{Q}_{r}(\la)$ (injective hull of $L_r(\la)$ as a $G_rT$-module). 
\vskip .25cm 

The highest weight of $\widehat{Q}_{r}(\la)$ is $2(p^r-1)\rho+w_0\la$, and will be denoted by $\hat{\la}$ (since this latter notation does not refer to $r$ directly, one must understand its value by the given context).

\subsection{} Our goal is  show that if any lift of a projective indecomposable $G_r$-module has a good filtration or a Weyl filtration, then it is tilting and that is its unique $G$-structure. 
To start with, one needs to have some information about the existence of embeddings of Weyl modules and quotients of induced modules. 

\begin{lemma}\label{L:subandquot}
Let $\lambda \in X_r$ be such that
\[
\nabla(\hat{\lambda})/\Rad_{G_r} \nabla(\hat{\lambda}) \cong L(\lambda).
\]
If $M$ is a $G$-module that is isomorphic to $Q_r(\lambda)$ over $G_r$, then there are $G$-module homomorphisms
\[
\Delta(\hat{\lambda}) \hookrightarrow M \qquad \text{and} \qquad M \twoheadrightarrow \nabla(\hat{\lambda}).
\]
\end{lemma}

\begin{proof}
Assume that $\nabla(\hat{\lambda})/\Rad_{G_r} \nabla(\hat{\lambda}) \cong L(\lambda)$.  We will prove that if $M \cong Q_r(\lambda)$ over $G_r$, then there is a $G$-module homomorphism $M \twoheadrightarrow \nabla(\hat{\lambda})$.  Since $^{\tau}M \cong Q_r(\lambda)$ over $G_r$, the same argument (applied to $^{\tau}M$ rather than to $M$) will show that there is a $G$-module homomorphism $^{\tau}M \twoheadrightarrow \nabla(\hat{\lambda})$, hence by $\tau$-duality a $G$-module homomorphism $\Delta(\hat{\lambda}) \hookrightarrow M$.

Since $M$ is projective over $G_r$, it follows by the proposition and remarks in \cite[II.11.2]{rags} that $M$ has a filtration over $G_rB$ by baby Verma modules $\widehat{Z}^{\prime}_r(\mu)$ for $\mu \in X$, where $\widehat{Z}^{\prime}_r(\mu) := \ind_{B}^{G_rB}\mu$ with $\mu$ considered as a one-dimensional $B$-module.  Moreover, this filtration can be sorted in ascending order on $\mu$ so that there is a surjective homomorphism onto the factor of highest weight, namely a surjective $G_rB$-homomorphism $M \twoheadrightarrow \widehat{Z}^{\prime}_r(\hat{\lambda})$.  

By composition of induction, one has 
\[
\Ind_{G_rB}^G \widehat{Z}^{\prime}_r(\hat{\lambda}) \cong \nabla(\hat{\lambda}).
\]
By Frobenius reciprocity, one then has 
\[
\Hom_{G}(M,\nabla(\hat{\lambda})) \cong \Hom_{G_rB}(M,\widehat{Z}^{\prime}_r(\hat{\lambda})).
\]
From \cite[Proposition I.3.4]{rags}, this isomorphism can be given by composing a $G$-module homomorphism on the left with the surjective $G_rB$-module ``evaluation" homomorphism
\[
\varepsilon_{\widehat{Z}^{\prime}_r(\hat{\lambda})}: \nabla(\hat{\lambda}) \rightarrow \widehat{Z}^{\prime}_r(\hat{\lambda}).
\]
Every simple $G$-module is semisimple over $G_r$, and $\nabla(\hat{\lambda})/\Rad_{G_r} \nabla(\hat{\lambda}) \cong L(\lambda)$, therefore $\Rad_{G_r} \nabla(\hat{\lambda}) = \Rad_{G} \nabla(\hat{\lambda})$.  From this it also follows that if the $G$-module homomorphism
\[
\varphi: M \rightarrow \nabla(\hat{\lambda})
\]
is not surjective, then
\[
\varphi(M) \subseteq \Rad_{G_r} \nabla(\hat{\lambda}).
\]
Since $\varepsilon_{\widehat{Z}^{\prime}_r(\hat{\lambda})}$ is in particular a homomorphism of $G_r$-modules, 
\[
\varepsilon_{\widehat{Z}^{\prime}_r(\hat{\lambda})}(\Rad_{G_r} \nabla(\hat{\lambda}) ) \subseteq  \Rad_{G_r} \widehat{Z}^{\prime}_r(\hat{\lambda}).
\]
Thus,
\[
(\varepsilon_{\widehat{Z}^{\prime}_r(\hat{\lambda})} \circ \varphi) \in \Hom_{G_rB}(M,\widehat{Z}^{\prime}_r(\hat{\lambda}))
\]
is surjective if and only if $\varphi$ is surjective.  Since there are surjective maps in $\Hom_{G_rB}(M,\widehat{Z}^{\prime}_r(\hat{\lambda}))$, there must also be surjective maps in $\Hom_{G}(M,\nabla(\hat{\lambda}))$.
\end{proof}

\subsection{} The methods  used in the construction of the tilting shell in Section \ref{S:shell} may now be used to show that if a projective indecomposable $G_r$-module indeeds lifts to a tilting module (e.g., when Donkin's Tilting Module conjecture holds), then this is the unique $G$-structure on the module. 

\begin{prop}
Let $\lambda \in X_r$, and suppose that $T(\hat{\lambda}) \cong Q_r(\lambda)$ over $G_r$.  If $M$ is another $G$-module such that $M \cong Q_r(\lambda)$ over $G_r$, then $M \cong T(\hat{\lambda})$ over $G$. 
\end{prop}

\begin{proof}
If $T(\hat{\lambda}) \cong Q_r(\lambda)$ over $G_r$, then $T(\hat{\lambda})/\Rad_{G_r} T(\hat{\lambda}) \cong L(\lambda)$.  Since $\nabla(\hat{\lambda})$ is a homomorphic image of $T(\hat{\lambda})$, it follows that $\nabla(\hat{\lambda})/\Rad_{G_r} \nabla(\hat{\lambda}) \cong L(\lambda)$.

If $M$ is a $G$-module that is also isomorphic to $Q_r(\lambda)$ over $G_r$, then by Lemma \ref{L:subandquot}, there are $G$-module homomorphisms
\[
\Delta(\hat{\lambda}) \hookrightarrow M \qquad \text{and} \qquad M \twoheadrightarrow \nabla(\hat{\lambda}).
\]
By Proposition \ref{P:Weylsaturation}(a) we can embed $M$ into a good filtration module $V(M)$ in $C(\le \hat{\lambda})$ such that $V(M)/M$ has a Weyl-filtration.  We will show that there is an injection of $T(\hat{\lambda})$ into $V(M)$, and use this fact to inductively prove that $M/\tr_{\le \mu} M$ has a good filtration for all $\mu$.  By Proposition \ref{P:Weylsaturation}(b) it will follow that $M=V(M) \cong T(\hat{\lambda})$.

To see that $T(\hat{\lambda})$ embeds into the good-filtration module $V(M)$, note that $T(\hat{\lambda})/\Delta(\hat{\lambda})$ has a Weyl filtration, so that $\Ext^1_G(T(\hat{\lambda})/\Delta(\hat{\lambda}),V(M))=0$.  This gives rise to a short exact sequence
\[
0 \rightarrow \Hom_G(T(\hat{\lambda})/\Delta(\hat{\lambda}),V(M)) \rightarrow \Hom_G(T(\hat{\lambda}),V(M)) \rightarrow \Hom_G(\Delta(\hat{\lambda}),V(M)) \rightarrow 0.
\]
One has $\soc_G \Delta(\hat{\lambda}) \subseteq \soc_G T(\hat{\lambda}) = L(\lambda)$, therefore $\soc_G \Delta(\hat{\lambda}) = \soc_G T(\hat{\lambda})$.  Since $\Delta(\hat{\lambda})$ injects into $M \subseteq V(M)$, this injection must extend to an injective $G$-module homomorphism
\[
\varphi: T(\hat{\lambda}) \rightarrow V(M).
\]

Fix a total ordering $\lambda_1,\lambda_2,\ldots,\lambda_s=\hat{\lambda}$ of the dominant weights $\nu$ with $\nu \le \hat{\lambda}$ such that if $\lambda_i \le \lambda_j$ then $i<j$.  All subsequent references to weight sets and inequalities in this proof will be according to this total ordering, noting that Proposition \ref{P:Weylsaturation} remains valid in this situation.

We will show by downward induction on $i<s$ that $M/\tr_{\le\lambda_i} M$ has a good filtration for all $i$, and that the same result holds for ${^{\tau}M}$, which by the end of the proof will show that in fact $M \cong {^{\tau}M}$. Note that $M/\tr_{\le \lambda_r} M = 0$.

First, the kernel of the surjection $M \twoheadrightarrow \nabla(\hat{\lambda})$ has weights that are all less than $\hat{\lambda}$, so $M/tr_{\le \lambda_{s-1}} M \cong \nabla(\lambda_s)$.  This applies also to $^{\tau}M$.

Assume now that for some $i<s-1$ that both $M/\tr_{\le \lambda_{i+1}} M$ and ${^{\tau}M}/\tr_{\le \lambda_{i+1}} {^{\tau}M}$ have good filtrations.  By Proposition \ref{P:Weylsaturation}(b), the weights in $V(M)/M$ are less than $\lambda_{i+1}$.  There is a Weyl filtration on $T(\hat{\lambda})$ whose factors can be arranged by descending order on highest weights (indeed, this is the natural filtration given by Ringel's construction).  Let $W(i+1) \subseteq T(\hat{\lambda})$ be the submodule containing all Weyl factors $\Delta(\mu)$ with $\mu \ge \lambda_{i+1}$.

Then $W(i+1)$ embeds into $V(M)$, and we consider the composition $W(i+1) \hookrightarrow V(M) \twoheadrightarrow V(M)/M.$ 
Since the weights in $V(M)/M$ are less than $\lambda_{i+1}$, any homomorpism from $W(i+1)$ to $V(M)/M$ is the zero map.  Therefore,  $W(i+1)$ embeds into $M$.  By a similar argument, $W(i+1)$ embeds into $^{\tau}M$.  By $\tau$-duality, there are surjections
\begin{equation}\label{E:surjections}
M \twoheadrightarrow {^{\tau}W(i+1)}   \qquad \text{and} \qquad {^{\tau}M} \twoheadrightarrow {^{\tau}W(i+1)}.
\end{equation}
By the $\tau$-dual correspondence between good filtrations and Weyl filtrations on $T(\hat{\lambda})$, it follows that 
\[
T(\hat{\lambda})/\tr_{\le \lambda_i} T(\hat{\lambda}) \cong {^{\tau}W(i+1)}.
\]
Since $M$ and ${^{\tau}M}$ have the same character as $T(\hat{\lambda})$, the kernels of the maps in (\ref{E:surjections}) must lie in $C(\le \lambda_i)$, and since the socles of the quotients consist of simple modules with larger weights, one has that the kernels are $\tr_{\le \lambda_i} M$ and $\tr_{\le \lambda_i} {^{\tau}M}$ respectively.  Consequently, $M/\tr_{\le \lambda_i} M$ and ${^{\tau}M}/\tr_{\le \lambda_i} {^{\tau}M}$ have good filtrations, finishing the inductive step.
\end{proof}

\subsection{} Combining this with additional use of $\tau$-duality allows us to obtain the main theorem.

\begin{theorem}\label{T:main2}
Suppose that there is $G$-module $M$ such that $M \cong Q_r(\lambda)$ over $G_r$, and such that $M$ has either a good filtration or a Weyl filtration.  Then $M$ is tilting, and it is the unique $G$-structure on a lift of $Q_r(\lambda)$.
\end{theorem}

\begin{proof}
By the previous proposition, it suffices to prove that $M$ is tilting, and, by ${\tau}$-duality, we need only work with the case that $M$ has a Weyl filtration. According to Theorem \ref{T:Tiltsubquot}, $M$ can be realized as a subquotient of its tilting shell $T(M)$, with $\hat{\lambda}$ being the highest weight of $T(M)$ and occurring with multiplicity one.  Since $M$ has a Weyl filtration, we find that the module $V(M)$ of Proposition \ref{P:Weylsaturation} is tilting, so $T(M)=V(M)$, thus there exists a  $G$-module injection
\[
f: M \rightarrow T(M).
\]
By ${\tau}$-duality, and the fact that ${^{\tau}T(M)} \cong T(M)$, there is a $G$-module surjection
\[
{^{\tau}f}: T(M) \rightarrow {^{\tau}M}.
\]
Since $T(M) \mid_{G_rT}  \cong {^{\tau}M} \oplus N$, where $N$ does not contain a summand isomorphic to $\widehat{Q}_r(\lambda)$, it follows that 
\[
{^{\tau}f} \circ f : M \rightarrow  {^{\tau}M}
\]
must be an isomorphism.  Hence,  $M \cong {^{\tau}M}$ and is tilting.
\end{proof}

\subsection{} Suppose that $M$ is a $G$-lift of $Q_r(\lambda)$ for some $\lambda \in X_r$.  The tilting shell $T(M)$, having highest weight $\hat{\la}$ with multiplicity one, clearly is of the form
\[
T(M) \cong T(\hat{\la}) \oplus \bigoplus_{\gamma < \hat{\la}} T(\gamma)^{\oplus n_{\gamma}}
\]
for integers $n_{\gamma} \ge 0$.  It is possible that one always has $T(M) \cong T(\hat{\la})$.  We plan to explore this further in future work, but for now observe that the tilting shells will not be indecomposable in general, even when taking the tilting shell of a simple module.  

To see this, let $G=SL_3$ and $p=3$.  The fundamental dominant weights are $\varpi_1$ and $\varpi_2$, and we write $(a_1,a_2)$ as shorthand for $a_1\varpi_1+a_2\varpi_2$.  The Weyl module $\Delta(3,2)$ is uniserial, with composition factors (from top to bottom): $L(3,2), L(1,3), L(2,1)$, while $\Delta(1,3)$ has composition factors $L(1,3), L(2,1)$, and $\Delta(2,1) \cong L(2,1)$.  The tilting module $T(3,2)$ has Weyl factors $\Delta(2,1), \Delta(1,3), \Delta(3,2)$, while $T(1,3)$ has Weyl factors $\Delta(2,1)$ and $\Delta(1,3)$.  The submodule structures of $T(3,2)$ and $T(1,3)$ are
\[
\begin{tikzpicture}[scale=1]
    % Define nodes with absolute vertical coordinates
    \node (top) at (0, 5) {$L(2,1)$};
    \node (midup) at (0, 4) {$L(1,3)$};
    \node (left1) at (-3, 3) {$T(3,2)$};
    \node (left2) at (-2, 3) {$\cong$};
    \node (midleft) at (-1, 3) {$L(2,1)$};
    \node (mid) at (0, 3) {$\oplus$};
    \node (midright) at (1, 3) {$L(3,2)$};
    \node (middown) at (0, 2) {$L(1,3)$};
    \node (bot) at (0, 1) {$L(2,1)$};

    % Draw edges
    \draw (bot) -- (middown);
    \draw (middown) -- (midleft);
    \draw (middown) -- (midright);
    \draw (midup) -- (midleft);
    \draw (midup) -- (midright);
    \draw (top) -- (midup);

    \node (2ndtop) at (6, 4) {$L(2,1)$};
    \node (2ndleft1) at (4, 3) {$T(1,3)$};
    \node (2ndleft2) at (5, 3) {$\cong$};
    \node (2ndmid) at (6, 3) {$L(1,3)$.};
    \node (2ndbot) at (6, 2) {$L(2,1)$};

    % Draw edges
    \draw (2ndbot) -- (2ndmid);
    \draw (2ndtop) -- (2ndmid);
\end{tikzpicture}
\]
One can check that $L(3,2)$ has good filtration dimension $1$, and since it is a simple module it is self $\tau$-dual.  Hence, the tilting shell $T(L(3,2))$ of the module $L(3,2)$ will be this tilting module:
\[
\begin{tikzpicture}[scale=1]
    % Define nodes with absolute vertical coordinates
    \node (top) at (0, 3) {$T(1,3)$};
    \node (left1) at (2.75, 2) {$T(3,2) \oplus T(2,1)$.};
    \node (left2) at (1, 2) {$\cong$};
    \node (mid) at (0, 2) {$L(3,2)$};
    \node (bot) at (0, 1) {$T(1,3)$};

    % Draw edges
    \draw (bot) -- (mid);
    \draw (top) -- (mid);
\end{tikzpicture}
\]
Of course, $L(3,2)$ is a subquotient of $T(3,2)$.  The other tilting summand is unnecessary, if one simply wants to exhibit $L(3,2)$ as a subquotient of a tilting module, but this is what the process of saturating by stacking Weyl modules, $\tau$-dualizing, and then repeating produces.  It is worth noting that $T(3,2) \oplus T(2,1)$, though not minimal, is a more symmetric choice than is $T(3,2)$.  This is because in $T(3,2) \oplus T(2,1)$ one has  $L(3,2)$ being extended both above and below by a copy of $T(1,3)$.  On the other hand, while $T(1,3)$ both embeds into and is a homomorphic image of $T(3,2)$, the composition of these maps is nonzero, and  will have image $L(2,1)$, as can be seen from the submodule diagram of $T(3,2)$. 

\subsection{}
The work of Donkin and Geranios \cite{DG26} provides us with the only known example of a non-tilting $G$-structure on some  $Q_r(\la)$.  Let $G$ be the simple algebraic group of type $\text{G}_2$ in characteristic $p=2$.  Let $\varpi_1$ and $\varpi_2$ denote the fundamental dominant weights, and write $(a,b) := a\varpi_1+b\varpi_2$.

In \cite{BNPS20} we showed that $T(2,2)|_{G_1} \cong Q_1(0,0) \oplus Q_1(0,1)^{\oplus n}$ with $1\le n\le 2$, and $T(2,1)|_{G_1} \cong Q_1(0,1)$.  Donkin and Geranios added to this by deducing that $n=2$, and, moreover, showed that $Q_1(0,0)$ appears as a $G$-subquotient of $T(2,2)$.  Their work, stated in terms of minimal tilting complexes, says that $Q_1(0,0)$ lifts to a $G$-module $M$ such that $C_{\mathrm{min}}(M)$ is
\[
0 \rightarrow T(2,1) \rightarrow T(2,2) \rightarrow T(2,1) \rightarrow 0.
\]
From the tilting shell perspective, $T(Q_1(0,0)) = T(2,2)$.  We do not yet know if all such lifts of $Q_1(0,0)$ have a minimal complex with these same terms, nor if all lifts are all necessarily isomorphic as $G$-modules.

%%%%%%%%%%%%%%%%%%%%%%%%%%%%%%%%%%
\providecommand{\bysame}{\leavevmode\hbox
to3em{\hrulefill}\thinspace}

\end{document}